\documentclass[preprint,12pt]{elsarticle}

\biboptions{sort&compress}

\usepackage{color}
\usepackage{amssymb}
\usepackage{amsthm}
\usepackage{amsmath}
\usepackage{epic}
\usepackage{CJK}
\usepackage{setspace}
\usepackage{bm}
\usepackage{graphicx} 
\usepackage{epstopdf}
\newtheorem{theorem}{Theorem}[section]
\newtheorem{corollary}[theorem]{Corollary}
\newtheorem{lemma}[theorem]{Lemma}

\newtheorem{remark}{Remark}

\journal{~~}

\begin{document}
\begin{spacing}{1.15}
\begin{CJK*}{GBK}{song}
\begin{frontmatter}
\title{\textbf{Spectra of centered adjacency tensors of Erd\H{o}s--R\'enyi random uniform hypergraphs}}

\author[label a]{Chunmeng Liu\corref{cor}}\ead{liuchunmeng214@nenu.edu.cn/liuchunmeng0214@126.com}
\author[label b]{Changjiang Bu}\ead{buchangjiang@hrbeu.edu.cn}
\cortext[cor]{Corresponding author}

\address[label a]{Academy for Advanced Interdisciplinary Studies, Northeast Normal University, Changchun 130024, PR China}
\address[label b]{School of Mathematical Sciences, Harbin Engineering University, Harbin 150001, PR China}

\begin{abstract}
Let \(r\ge 2\) be a fixed even integer, and let \(G\sim G^{(r)}(n,p)\) be an Erd\H{o}s--R\'enyi random \(r\)-uniform hypergraph with fixed \(p\in(0,1)\). 
We prove a high-probability two-sided bound of the largest \(H\)-eigenvalue, the smallest \(H\)-eigenvalue, and the spectral radius of the centered adjacency tensor $\mathcal W=\mathcal A_G-p\mathcal K_n^{(r)}$.
We also study a planted-clique model on $n$ vertices: for a deterministic set \(Q\subset\{1,\ldots,n\}\) with \(|Q|=k\), every \(r\)-subset of \(Q\) is an edge and every other \(r\)-subset is present independently with probability \(p\). 
Let \(\mathcal T_Q\) be its centered adjacency tensor. 
We establish stability estimates for vectors \(\mathbf x\) with \(\|\mathbf x\|_r=1\) that nearly attain $R(\mathcal T_Q)=\max_{\|\mathbf y\|_r=1}|\mathcal T_Q\mathbf y^r|$, that is, \(|\mathcal T_Q\mathbf x^r|\ge R(\mathcal T_Q)-\eta\) for some \(\eta\ge0\). 
When \(k/\sqrt n\to\infty\) and \(\eta=o(k^{r-1})\), with high probability, every such vector satisfies
\[
\bigl\||\mathbf x|-k^{-1/r}\mathbf 1_Q\bigr\|_r\to0,
\]
where \(\mathbf 1_Q\in\mathbb R^n\) denotes the indicator vector of \(Q\). 
Moreover, the \(k\) vertices corresponding to the largest coordinates of \(|\mathbf x|\) recover most of \(Q\).
\end{abstract}

\end{frontmatter}

\section{Introduction}
Random graphs and their spectra have been studied since the introduction of the Erd\H{o}s--R\'enyi random graph model \cite{ErdosRenyi1960}. 
In the model $G(n,p)$, every pair of vertices is independently selected as an edge with probability $p$. 
The adjacency matrix of $G(n,p)$ is a random symmetric matrix whose entries above the diagonal are independent Bernoulli random variables. 
For fixed $p\in(0,1)$, the adjacency matrix of $G(n,p)$ has a leading eigenvalue of order $np$, whereas the remaining eigenvalues have scale of order $\sqrt{n}$ \cite{FurediKomlos1981,AlonKrivelevichVu2002}.
After centering and normalization, the empirical spectral distribution is governed by the semicircle law \cite{ErdosKnowlesYauYin2012,ErdosKnowlesYauYin2013}.  
The spectral norm of the adjacency matrix and its concentration properties have been studied for Erd\H{o}s--R\'enyi graphs \cite{Vu2007}.
Results on eigenvector bounds and asymptotics for Erd\H{o}s--R\'enyi graphs and related random matrices can be found in \cite{TranVuWang2013,ORourkeVuWang2016}.

Spectral properties of random graph matrices provide a tool for recovering hidden structures.
An example is the planted-clique model, introduced by Jerrum \cite{Jerrum1992}. 
In the model $G(n,p,k)$, a set $Q$ of $k$ vertices is selected and all pairs contained in $Q$ are forced to be edges, while the remaining edges are generated independently with probability $p$.
The planted-clique problem asks for the recovery of $Q$ from the resulting graph.
Spectral algorithms for the planted-clique problem were developed by Alon, Krivelevich, and Sudakov. 
With $p=1/2$, their algorithm recovers a planted clique of size $k\geq C\sqrt{n}$, where $C$ is a constant \cite{AlonKrivelevichSudakov1998}. 

A generalization of graphs is the $r$-uniform hypergraph, in which every edge contains exactly $r$ vertices. 
Such hypergraphs can be represented by symmetric tensors. 
The tensor eigenvalue was introduced independently by Qi and Lim \cite{Qi2005,Lim2005}.
Cooper and Dutle studied uniform hypergraphs via spectra of the adjacency tensor \cite{CooperDutle2012}.
Tensor-based spectral hypergraph theory has been extensively studied and has yielded many results \cite{KeevashLenzMubayi2014,FanHuangBaoZhuanSunLi2019,LiMohar2019,ClarkCooper2021,EllinghamLuWang2022,GaoChangHou2022,ChenvanDamBu2024}.
It is therefore natural to investigate the spectral properties of Erd\H{o}s--R\'enyi random hypergraphs and related random tensors.
Let $\mathcal{A}(G^{(r)}(n,p))$ denote the adjacency tensor of Erd\H{o}s--R\'enyi random $r$-uniform hypergraphs $G^{(r)}(n,p)$.
Cooper proved that the spectral radius of the difference between the all-ones tensor and the adjacency tensor of \(G^{(r)}(n,p)\) is \(O\!\left(n^{(r-1)/2}\sqrt{\log n}\right)\) with high probability for fixed \(r\) and \(p\in(0,1)\) \cite{Cooper2020}.

In this paper, we study the spectra of centered adjacency tensors, as defined in \eqref{def:centred-adj.tensor}, of Erd\H{o}s--R\'enyi random $r$-uniform hypergraphs, where $r\geq 2$ is a fixed even integer. 
Our first result shows that the largest \(H\)-eigenvalue and the smallest \(H\)-eigenvalue, as well as the spectral radius, of the centered adjacency tensor are of order $n^{(r-1)/2}$ with exponentially high probability (Theorem \ref{thm:random-spectrum}).
We also study a planted-clique model for $r$-uniform hypergraphs, where every $r$-subset of a fixed set $Q\subset\{1,\ldots,n\}$, $|Q|=k$, is included as an edge, while all other $r$-subsets are included independently with probability $p$. 
Our second result shows that, with high probability, every unit $\ell_r$-norm vector that is $\eta$-near-extremal for the homogeneous polynomial associated with the centered adjacency tensor of the planted-clique model is close in $\ell_r$ distance, after taking coordinatewise absolute values, to the normalized indicator vector of $Q$ (Theorem~\ref{thm:large-planted}).
Moreover, selecting the $k$ vertices corresponding to the largest coordinates of such a vector yields approximate recovery of $Q$ (Corollary~\ref{cor:support-recovery-rate}).

The rest of the paper is organized as follows. 
Section 2 introduces the notation and recalls basic facts about tensor eigenvalues and concentration inequalities. 
Section 3 establishes the high-probability spectral estimates for centered random adjacency tensors.
Section 4 studies near-extremizers of the centered adjacency tensor in the planted-clique model and proves the resulting recovery guarantees for the planted-clique.

\section{Preliminaries}

Let $\mathbb{C}$ and $\mathbb{R}$ denote the fields of complex and real numbers, respectively, and let $\mathbb{C}^n$ and $\mathbb{R}^n$ denote the corresponding $n$-dimensional vector spaces. 
For $q \geq 1$ and $\mathbf{x}=(x_1,\ldots,x_n)^T\in\mathbb{C}^n$, define
$
\|\mathbf{x}\|_q
=
\left(\sum_{i=1}^n |x_i|^q\right)^{1/q}.
$
For a tensor $\mathcal{T}=(t_{i_1\cdots i_m})$ of order $m$ and dimension $n$, and a vector $\mathbf{x}=(x_1,\ldots,x_n)^T\in\mathbb{C}^n$, define $\mathcal{T}\mathbf{x}^{m-1}\in\mathbb{C}^n$ by
\[
(\mathcal{T}\mathbf{x}^{m-1})_i
=
\sum_{i_2,\ldots,i_m=1}^n
t_{ii_2\cdots i_m}x_{i_2}\cdots x_{i_m},
\qquad i=1,\ldots,n.
\]
For an integer $k\geq 0$, write $\mathbf{x}^{[k]}=(x_1^k,\ldots,x_n^k)^T$. 
A scalar $\lambda\in\mathbb{C}$ is called an \emph{eigenvalue} of $\mathcal{T}$ if there exists a nonzero vector $\mathbf{x}\in\mathbb{C}^n$ such that
\[
\mathcal{T}\mathbf{x}^{m-1}=\lambda \mathbf{x}^{[m-1]}.
\]
Such a vector $\mathbf{x}$ is called an \emph{eigenvector} associated with $\lambda$. 
If $\lambda\in\mathbb{R}$ and the associated eigenvector can be chosen in $\mathbb{R}^n$, then $\lambda$ is called an \emph{H-eigenvalue} and that real vector is called an \emph{H-eigenvector} of $\mathcal{T}$ \cite{Qi2005}. 
The \emph{spectral radius} of $\mathcal{T}$ is
\[
\rho(\mathcal{T})
=
\max\{|\lambda|:\lambda\text{ is an eigenvalue of }\mathcal{T}\}.
\]
For an order-$m$, dimension-$n$ tensor $\mathcal{T}$ and vectors $\mathbf{y}_1,\ldots,\mathbf{y}_m\in\mathbb{C}^n$, define the associated multilinear form by
\[
\mathcal{T}[\mathbf{y}_1,\ldots,\mathbf{y}_m]
=
\sum_{i_1,\ldots,i_m=1}^n
t_{i_1\cdots i_m}
(\mathbf{y}_1)_{i_1}\cdots(\mathbf{y}_m)_{i_m}.
\]
In particular, write $ \mathcal{T}\mathbf{y}^m = \mathcal{T}[\mathbf{y},\ldots,\mathbf{y}]$.
A tensor is called \emph{symmetric} if its entries are invariant under every permutation of their indices.

Throughout the paper, let $r\geq 2$ be a fixed even integer. 
For a real symmetric tensor $\mathcal{T}$ of order $r$ and dimension $n$, define
\[
\lambda^+(\mathcal{T})
=
\max_{\|\mathbf{x}\|_r=1}\mathcal{T}\mathbf{x}^r,
\qquad
\lambda^-(\mathcal{T})
=
\min_{\|\mathbf{x}\|_r=1}\mathcal{T}\mathbf{x}^r,
\]
and
\[
R(\mathcal{T})
=
\max_{\|\mathbf{x}\|_r=1}|\mathcal{T}\mathbf{x}^r|.
\]

\begin{lemma}[{\cite{Qi2005,LiQiYu2013}}]
\label{lem:rayleigh_H_eigen}
Let $\mathcal{T}$ be a real symmetric tensor of even order $r$ and dimension $n$. 
Then
\[
\lambda^+(\mathcal{T})
=
\max_{\|\mathbf{x}\|_r=1}\mathcal{T}\mathbf{x}^r
\quad\text{and}\quad
\lambda^-(\mathcal{T})
=
\min_{\|\mathbf{x}\|_r=1}\mathcal{T}\mathbf{x}^r
\]
are well-defined and attained. 
Moreover, if $\mathbf{x}^+$ and $\mathbf{x}^-$ are, respectively, a global maximizer and a global minimizer, then
\[
\mathcal{T}(\mathbf{x}^\pm)^{r-1}
=
\lambda^\pm(\mathcal{T})(\mathbf{x}^\pm)^{[r-1]}.
\]
Consequently, $\mathbf{x}^+$ and $\mathbf{x}^-$ are H-eigenvectors of $\mathcal{T}$, with corresponding H-eigenvalues $\lambda^+(\mathcal{T})$ and $\lambda^-(\mathcal{T})$, respectively. 
In particular, $\lambda^+(\mathcal{T})$ and $\lambda^-(\mathcal{T})$ are, respectively, the largest and smallest H-eigenvalues of $\mathcal{T}$.
\end{lemma}

Fix $p\in(0,1)$. 
Let $G\sim G^{(r)}(n,p)$ be the Erd\H{o}s--R\'enyi random $r$-uniform hypergraph on the vertex set $[n]:=\{1,\ldots,n\}$.
Thus, each $r$-element subset $e\in\binom{[n]}{r}$ is included in the edge set $E(G)$ independently with probability $p$. 
Equivalently, the edge indicators $\bigl(\mathbf{1}_{\{e\in E(G)\}}\bigr)_{e\in\binom{[n]}{r}}$ are independent Bernoulli random variables with parameter $p$.
For each $e\in\binom{[n]}{r}$, define the centered edge variable
\[
\xi_e
:=
\mathbf{1}_{\{e\in E(G)\}}-p
=
\begin{cases}
1-p, & e\in E(G),\\
-p, & e\notin E(G).
\end{cases}
\]
Then the variables $(\xi_e)_{e\in\binom{[n]}{r}}$ are independent and satisfy $\mathbb{E}[\xi_e]=0, \operatorname{Var}(\xi_e)=p(1-p)$.

The adjacency tensor $\mathcal{A}_G$ of $G$ is the order-$r$ and dimension-$n$ tensor defined as follows \cite{CooperDutle2012}:
\[
(\mathcal{A}_G)_{i_1\cdots i_r}
:=
\begin{cases}
\frac{1}{(r-1)!}, & \text{if $i_1,\ldots,i_r$ are pairwise distinct and }
       \{i_1,\ldots,i_r\}\in E(G),\\
0, & \text{otherwise}.
\end{cases}
\]
The adjacency tensor of the complete $r$-uniform hypergraph on $[n]$ is denoted by  $\mathcal{K}_n^{(r)}$.
Define the centered adjacency tensor by
\begin{align}\label{def:centred-adj.tensor}
\mathcal{W}
:=
\mathcal{W}(G,p)
:=
\mathcal{A}_G-p\mathcal{K}_n^{(r)}.
\end{align}
For pairwise distinct indices $i_1,\ldots,i_r$, its entries satisfy
\begin{align*} 
\mathcal{W}_{i_1\cdots i_r} = \frac{1}{(r-1)!}
\left(
\mathbf 1_{\{\{i_1,\ldots,i_r\}\in E(G)\}}-p
\right)
=
\frac{\xi_{\{i_1,\ldots,i_r\}}}{(r-1)!},
\end{align*}
whereas $\mathcal{W}_{i_1\cdots i_r}=0$ whenever two indices coincide. 
For $\mathbf{x}=(x_1,\ldots,x_n)^T\in\mathbb{R}^n$, the associated homogeneous polynomial is
\[
\begin{aligned}
\mathcal{W}\mathbf{x}^r
&=
\sum_{i_1,\ldots,i_r=1}^n
\mathcal{W}_{i_1\cdots i_r}
x_{i_1}\cdots x_{i_r}\\
&=
\frac{1}{(r-1)!}\sum_{\substack{i_1,\ldots,i_r\in[n]\\
                 \text{pairwise distinct}}}
\xi_{\{i_1,\ldots,i_r\}}
x_{i_1}\cdots x_{i_r}\\
&=
r\sum_{e\in\binom{[n]}{r}}
\xi_e\prod_{i\in e}x_i.
\end{aligned}
\]

The following probabilistic inequalities will be used in the proofs.

\begin{lemma}[Hoeffding's inequality {\cite{Hoeffding1963}}]
\label{lem:Hoeffding}
Let $X_1,\ldots,X_m$ be independent real-valued random variables satisfying $a_k \le X_k \le b_k$ for some constants $a_k < b_k$ and $k = 1,\ldots,m$. 
Set $S = \sum_{k=1}^m X_k$.
Then for every $t > 0$,
\[
    \mathbb P\bigl\{|S - \mathbb E S| \ge t\bigr\}
    \;\le\;
    2\,\exp\!\left(
        -\,\frac{2\,t^2}
                 {\sum_{k=1}^m (b_k - a_k)^2}
    \right).
\]
\end{lemma}

\begin{lemma}[Paley--Zygmund inequality \cite{PaleyZygmund1932}]
\label{lem:paley-zygmund}
Let $X$ be a nonnegative random variable with $0<\mathbb{E}X^{2}<\infty$, and let $\theta\in(0,1)$. 
Then
\begin{equation*}
    \mathbb{P}\bigl\{X\ge \theta\,\mathbb{E}X\bigr\}
    \;\ge\;
    (1-\theta)^{2}\,
    \frac{(\mathbb{E}X)^{2}}{\mathbb{E}X^{2}} .
\end{equation*}
\end{lemma}

\begin{lemma}[Chernoff bound \cite{DubhashiPanconesi2009}]
\label{lem:chernoff-binomial-lower}
Let $X_1,\ldots,X_n$ be independent real-valued random variables satisfying $0 \le X_k \le 1$ for $k = 1,\ldots,n$. 
Set $K = \sum_{k=1}^n X_k$.
Let \(0<\delta<1\). 
Then
\[
    \mathbb{P}\bigl\{K\le (1-\delta)\mathbb E K\bigr\}
    \;\le\;
    \exp\!\left(-\frac{\delta^2}{2}\,\mathbb E K\right).
\]
\end{lemma}

\section{Spectral bounds of the centered adjacency tensor}

We first state the main result for the centered adjacency tensor.

\begin{theorem}\label{thm:random-spectrum}
There are constants $c,C>0$, depending only on $r,p$, such that with probability at least $1-Ce^{-cn}$,
\begin{align}
 c n^{(r-1)/2}
 \leq \lambda^+(\mathcal W)
 \leq R(\mathcal W)
 \leq C n^{(r-1)/2},
 \label{equ_1}
\end{align}
and
\begin{align}
 c n^{(r-1)/2}
 \leq -\lambda^-(\mathcal W)
 \leq R(\mathcal W)
 \leq C n^{(r-1)/2}.
 \label{equ_2}
\end{align}
Moreover, with probability at least $1-Ce^{-cn}$,
\begin{align}
 c n^{(r-1)/2}
 \leq \rho(\mathcal W)
 \leq C n^{(r-1)/2}.
 \label{equ_3}
\end{align}
\end{theorem}

\begin{remark}
When \(r=2\), the adjacency tensor is the adjacency matrix and
\[
\mathcal W=A_G-p(J_n-I_n),
\]
where \(A_G\) is the adjacency matrix of \(G(n,p)\) and \(J_n\) is the all-ones matrix. 
Thus the conclusion of Theorem~\ref{thm:random-spectrum} reduces to the classical spectral scaling for centered Erd\H{o}s--R\'enyi adjacency matrices \cite{FurediKomlos1981,AlonKrivelevichVu2002,ErdosKnowlesYauYin2012,ErdosKnowlesYauYin2013}.
\end{remark}

The following is the proof of Theorem \ref{thm:random-spectrum}.

\subsection{Upper bounds of (\ref{equ_1}) and (\ref{equ_2})}

For an order-$r$ dimension-$n$ tensor $\mathcal T$, define its Euclidean norm by
\[
 \|\mathcal T\|_{E}
 =
 \sup_{\|\mathbf{x}_1\|_2=\cdots=\|\mathbf{x}_r\|_2=1}
 |\mathcal T[\mathbf{x}_1,\ldots,\mathbf{x}_r]|,
\]
where $\mathbf{x}_j\in\mathbb C^n$ for $j=1,\ldots,r$.

\begin{lemma}\label{lem:inj}
There are constants $c,C>0$, depending only on $r,p$, such that
\[
 \mathbb P\left\{
   \|\mathcal W\|_E>C\sqrt n
 \right\}
 \leq Ce^{-cn}.
\]
\end{lemma}

\begin{proof}

By the definition of the tensor $\mathcal W$,
\[
 \mathcal W[\mathbf{x}_1,\ldots,\mathbf{x}_r]
 =
 \frac{1}{(r-1)!}\sum_{\substack{i_1,\ldots,i_r\in[n]\\
                  \text{pairwise distinct}}}
 \xi_{\{i_1,\ldots,i_r\}}
 \prod_{j=1}^r (\mathbf{x}_j)_{i_j}.
\]
For each \(e\in\binom{[n]}{r}\), fix an ordering $e=\{v_1,\ldots,v_r\}$.
Let \(S_r\) denote the symmetric group on \([r]\), namely, the set of all permutations of \([r]\). 
The ordered \(r\)-tuples of pairwise distinct vertices whose underlying unordered set is \(e\) are precisely $(v_{\pi(1)},\ldots,v_{\pi(r)})$ for $\pi\in S_r$.
Therefore, reindexing the sum according to the underlying unordered sets gives
\[
\mathcal W[\mathbf{x}_1,\ldots,\mathbf{x}_r]
=
\sum_{e\in\binom{[n]}{r}}\xi_e c_e,
\]
where $c_e = \frac{1}{(r-1)!}\sum_{\pi\in S_r}\prod_{j=1}^r (\mathbf{x}_j)_{v_{\pi(j)}}$.
The value of \(c_e\) does not depend on the chosen ordering \((v_1,\ldots,v_r)\) of the vertices in \(e\).
For each $e$, the Cauchy--Schwarz inequality gives
\[
 \begin{aligned}
 |c_e|^2
 =
 \left|\frac{1}{(r-1)!}\sum_{\pi\in S_r}
       \prod_{j=1}^r (\mathbf{x}_j)_{v_{\pi(j)}}\right|^2
 \leq
 \frac{r!}{((r-1)!)^2}\sum_{\pi\in S_r}
       \prod_{j=1}^r |(\mathbf{x}_j)_{v_{\pi(j)}}|^2.
 \end{aligned}
\]
Now sum over $e$. As $e$ ranges over the $r$-element subsets and $\pi$ ranges over $S_r$, the ordered tuple $(v_{\pi(1)},\ldots,v_{\pi(r)})$ ranges over every ordered pairwise-distinct $r$-tuple exactly once. 
Hence

\begin{align}
 \sum_{e\in\binom{[n]}{r}} |c_e|^2
 &\leq \frac{r!}{((r-1)!)^2}
   \sum_{\substack{i_1,\ldots,i_r\in[n]
                   \text{pairwise distinct}}}
      \prod_{j=1}^r |(\mathbf{x}_j)_{i_j}|^2  \nonumber \\
 &\leq \frac{r!}{((r-1)!)^2}
   \sum_{i_1,\ldots,i_r\in[n]}
      \prod_{j=1}^r |(\mathbf{x}_j)_{i_j}|^2 \nonumber \\
 &=\frac{r!}{((r-1)!)^2}\prod_{j=1}^r
       \left(\sum_{i=1}^n |(\mathbf{x}_j)_i|^2\right)
 =\frac{r!}{((r-1)!)^2}.
 \label{equ_4}
\end{align}
The second inequality follows because all summands are nonnegative, and the last equality uses $\|x_j\|_2=1$.

Set $Z:=\mathcal W[\mathbf{x}_1,\ldots,\mathbf{x}_r]$. 
Since the $\xi_e$ are independent and have mean zero, both $\operatorname{Re}Z$ and $\operatorname{Im}Z$ are sums of independent mean-zero real random variables. 
For example,
\[
 \operatorname{Re}Z
 =\sum_e \xi_e\,\operatorname{Re}(c_e).
\]
The random variable $\xi_e$ takes the two values $1-p$ and $-p$, whose difference is $1$. 
Therefore the summand $\xi_e\operatorname{Re}(c_e)$ has range length $|\operatorname{Re}(c_e)|$. 
By (\ref{equ_4}),
\[
 \sum_e |\operatorname{Re}(c_e)|^2
 \leq \sum_e |c_e|^2
 \leq \frac{r!}{((r-1)!)^2}.
\]
Lemma \ref{lem:Hoeffding} consequently yields, for every $u>0$,
\[
 \mathbb P\{|\operatorname{Re}Z|\geq u\}
 \leq 2\exp\left(-\frac{2((r-1)!)^2u^2}{r!}\right).
\]
The same argument applies to $\operatorname{Im}Z$. 
If $|Z|\geq t$, then at least one of $|\operatorname{Re}Z|$ and $|\operatorname{Im}Z|$ is at least $t/\sqrt{2}$. 
A union bound therefore gives
\begin{align}
 \mathbb P\left\{
   |\mathcal W[\mathbf{x}_1,\ldots,\mathbf{x}_r]|\geq t
 \right\}
 \leq 4\exp\left(-\frac{((r-1)!)^2t^2}{r!}\right).
 \label{equ_5}
\end{align}

We identify $\mathbb C^n$ with $\mathbb R^{2n}$ through the real-linear isometry
\[
    (z_1,\ldots,z_n)
    \longmapsto
    \bigl(
        \operatorname{Re}z_1,\operatorname{Im}z_1,\ldots,
        \operatorname{Re}z_n,\operatorname{Im}z_n
    \bigr).
\]
Indeed, under this identification,
$
    \|\mathbf{z}\|_2^2
    =
    \sum_{j=1}^n |z_j|^2
    =
    \sum_{j=1}^n
    \left(
        (\operatorname{Re}z_j)^2
        +
        (\operatorname{Im}z_j)^2
    \right).
$
Thus, the complex unit sphere
$
    S_{\mathbb C}^{n-1}
    :=
    \{\mathbf{z}\in\mathbb C^n:\|\mathbf{z}\|_2=1\}
$
is identified with the real unit sphere
$
    S^{2n-1}
    :=
    \{\mathbf{x}\in\mathbb R^{2n}:\|\mathbf{x}\|_2=1\}.
$

For $\varepsilon>0$, a finite subset $\mathcal N\subseteq S_{\mathbb C}^{n-1}$ is called an $\varepsilon$-net of $S_{\mathbb C}^{n-1}$ if, for every $\mathbf{x}\in S_{\mathbb C}^{n-1}$, there exists $\mathbf{y}\in\mathcal N$ such that
$
    \|\mathbf{x}-\mathbf{y}\|_2\leq\varepsilon.
$
Equivalently,
\[
    S_{\mathbb C}^{n-1}
    \subseteq
    \bigcup_{y\in\mathcal N}\overline{B}(\mathbf{y},\varepsilon),
\]
where, for $\mathbf{y}\in\mathbb C^n$ and $\rho>0$,
$
    B(\mathbf{y},\rho)
    :=
    \{\mathbf{x}\in\mathbb C^n:\|\mathbf{x}-\mathbf{y}\|_2<\rho\}
$
denotes the open Euclidean ball in the ambient real space $\mathbb C^n\cong\mathbb R^{2n}$, and $\overline{B}(\mathbf{y},\rho)$ denotes the corresponding closed ball.

We now construct such a net using the standard volumetric argument; see \cite[Section~4.2]{Vershynin2018}.
Let $\mathcal N$ be a maximal $\varepsilon$-separated subset of $S_{\mathbb C}^{n-1}$, meaning that
\[
    \|\mathbf{y}-\mathbf{y}'\|_2\geq\varepsilon
\]
for all distinct $\mathbf{y},\mathbf{y}'\in\mathcal N$, and that no additional point of $S_{\mathbb C}^{n-1}$ can be added while preserving this property. 
Since $S_{\mathbb C}^{n-1}$ is compact, such a maximal set exists and is finite.
The maximality of $\mathcal N$ implies that it is an $\varepsilon$-net. 
Indeed, if there were some $\mathbf{x}\in S_{\mathbb C}^{n-1}$ such that
\[
    \|\mathbf{x}-\mathbf{y}\|_2>\varepsilon
    \qquad
    \text{for every }\mathbf{y}\in\mathcal N,
\]
then $\mathcal N\cup\{\mathbf{x}\}$ would still be $\varepsilon$-separated, contradicting the maximality of $\mathcal N$.

We next estimate the cardinality of $\mathcal N$. 
The open Euclidean balls
\[
    B\left(\mathbf{y},\frac{\varepsilon}{2}\right),
    \qquad \mathbf{y}\in\mathcal N,
\]
are pairwise disjoint. 
Indeed, if a point $\mathbf{z}$ belonged to both $B(\mathbf{y},\varepsilon/2)$ and $B(\mathbf{y}',\varepsilon/2)$ for two distinct points $\mathbf{y},\mathbf{y}'\in\mathcal N$, then the triangle inequality would give
\[
    \|\mathbf{y}-\mathbf{y}'\|_2
    \leq
    \|\mathbf{y}-\mathbf{z}\|_2+\|\mathbf{z}-\mathbf{y}'\|_2
    <\varepsilon,
\]
contradicting the $\varepsilon$-separation of $\mathcal N$.
Moreover, since $\|\mathbf{y}\|_2=1$ for every $\mathbf{y}\in\mathcal N$, if $z\in B(\mathbf{y},\varepsilon/2)$, then
\[
    \|\mathbf{z}\|_2
    \leq
    \|\mathbf{z}-\mathbf{y}\|_2+\|\mathbf{y}\|_2
    <
    1+\frac{\varepsilon}{2}.
\]
Consequently,
\[
    \bigcup_{\mathbf{y}\in\mathcal N}
    B\left(\mathbf{y},\frac{\varepsilon}{2}\right)
    \subseteq
    B\left(0,1+\frac{\varepsilon}{2}\right).
\]
Let $\operatorname{vol}_{2n}$ denote the $2n$-dimensional Lebesgue measure on $\mathbb R^{2n}$. 
Since the balls on the left-hand side are pairwise disjoint, we obtain
\[
\begin{aligned}
    |\mathcal N|\,
    \operatorname{vol}_{2n}
    \left(
        B\left(0,\frac{\varepsilon}{2}\right)
    \right)
    =
    \sum_{\mathbf{y}\in\mathcal N}
    \operatorname{vol}_{2n}
    \left(
        B\left(\mathbf{y},\frac{\varepsilon}{2}\right)
    \right) 
    \leq
    \operatorname{vol}_{2n}
    \left(
        B\left(0,1+\frac{\varepsilon}{2}\right)
    \right).
\end{aligned}
\]
Writing
$
    v_{2n}
    :=
    \operatorname{vol}_{2n}(B(0,1)),
$
and using
$
    \operatorname{vol}_{2n}(B(0,\rho))
    =
    v_{2n}\rho^{2n},
$
we deduce that
\[
    |\mathcal N|\,
    v_{2n}
    \left(\frac{\varepsilon}{2}\right)^{2n}
    \leq
    v_{2n}
    \left(1+\frac{\varepsilon}{2}\right)^{2n}.
\]
Therefore,
\[
    |\mathcal N|
    \leq
    \left(
        \frac{1+\varepsilon/2}{\varepsilon/2}
    \right)^{2n}
    =
    \left(1+\frac{2}{\varepsilon}\right)^{2n}.
\]

We now choose
$
    \varepsilon=\frac{1}{2r}.
$
It follows that
\[
    |\mathcal N|
    \leq
    \left(1+\frac{2}{\varepsilon}\right)^{2n}
    =
    (1+4r)^{2n}.
\]
For every fixed ordered $r$-tuple $(\mathbf{y}_1,\ldots,\mathbf{y}_r)\in\mathcal N^r$, estimate (\ref{equ_5}), applied with $t=A\sqrt n$, yields
\[
    \mathbb P\left\{
        |\mathcal W[\mathbf{y}_1,\ldots,\mathbf{y}_r]|>A\sqrt n
    \right\}
    \leq
    4\exp\left(-\frac{((r-1)!)^2A^2n}{r!}\right).
\]
Since $\mathcal N^r$ contains exactly $|\mathcal N|^r$ ordered $r$-tuples, the union bound gives
\begin{align}
&\mathbb P\left\{
   \max_{(\mathbf{y}_1,\ldots,\mathbf{y}_r)\in\mathcal N^r}
   |\mathcal W[\mathbf{y}_1,\ldots,\mathbf{y}_r]|>A\sqrt n
 \right\}                                                    \nonumber \\ \nonumber
&\quad=
 \mathbb P\left(
   \bigcup_{(\mathbf{y}_1,\ldots,\mathbf{y}_r)\in\mathcal N^r}
   \left\{
      |\mathcal W[\mathbf{y}_1,\ldots,\mathbf{y}_r]|>A\sqrt n
   \right\}
 \right)                                                       \\ \nonumber
&\quad\leq
 \sum_{(\mathbf{y}_1,\ldots,\mathbf{y}_r)\in\mathcal N^r}
 \mathbb P\left\{
      |\mathcal W[\mathbf{y}_1,\ldots,\mathbf{y}_r]|>A\sqrt n
 \right\}                                                       \\ \nonumber
&\quad\leq
 4|\mathcal N|^r
 \exp\left(-\frac{((r-1)!)^2A^2n}{r!}\right)                              \\ \nonumber
&\quad\leq
 4(1+4r)^{2nr}
 \exp\left(-\frac{((r-1)!)^2A^2n}{r!}\right)                              \\ 
&\quad=
 4\exp\left(
    2nr\log(1+4r)-\frac{((r-1)!)^2A^2n}{r!}
 \right).
 \label{eq:net-union-bound}
\end{align}
Since $r$ is fixed, we may choose $A=A(r)>0$ sufficiently large that
\[
    \frac{((r-1)!)^2A^2}{r!}>2r\log(1+4r).
\]
Set
\[
    c=c(r)
    :=
    \frac{((r-1)!)^2A^2}{r!}-2r\log(1+4r)>0.
\]
Then
\[
    2nr\log(1+4r)-\frac{((r-1)!)^2A^2n}{r!}
    =
    -cn,
\]
and hence \eqref{eq:net-union-bound} implies
\[
    \mathbb P\left\{
       \max_{(\mathbf{y}_1,\ldots,\mathbf{y}_r)\in\mathcal N^r}
       |\mathcal W[\mathbf{y}_1,\ldots,\mathbf{y}_r]|>A\sqrt n
    \right\}
    \leq
    4e^{-cn}.
\]
Equivalently, with probability at least $1-4e^{-cn}$,
\[
    \max_{(\mathbf{y}_1,\ldots,\mathbf{y}_r)\in\mathcal N^r}
    |\mathcal W[\mathbf{y}_1,\ldots,\mathbf{y}_r]|
    \leq
    A\sqrt n.
\]

It remains to compare the supremum over the whole unit sphere with the maximum over the net. 
Set
\[
 M:=\|\mathcal W\|_E
 =
 \sup_{\|\mathbf{x}_1\|_2=\cdots=\|\mathbf{x}_r\|_2=1}
 |\mathcal W[\mathbf{x}_1,\ldots,\mathbf{x}_r]|.
\]
and
\[
    M_{\mathcal N}
    :=
    \max_{(\mathbf{y}_1,\ldots,\mathbf{y}_r)\in\mathcal N^r}
    |\mathcal W[\mathbf{y}_1,\ldots,\mathbf{y}_r]|.
\]
We shall prove
\[
    M\leq\frac{1}{1-r\varepsilon}M_{\mathcal N},
    \qquad r\varepsilon<1.
\]

To this end, let $\mathbf{x}_1,\ldots,\mathbf{x}_r\in\mathbb C^n$ be arbitrary unit vectors. 
Since $\mathcal N$ is an $\varepsilon$-net of the unit sphere, for each $j\in\{1,\ldots,r\}$ we may choose $\mathbf{y}_j\in\mathcal N$ such that
\[
    \|\mathbf{x}_j-\mathbf{y}_j\|_2\leq\varepsilon.
\]
In particular, $\|\mathbf{x}_j\|_2=\|\mathbf{y}_j\|_2=1$ for every $j$.
For $k=0,\ldots,r$, define
\[
    T_k
    :=
    \mathcal W[\mathbf{y}_1,\ldots,\mathbf{y}_k,\mathbf{x}_{k+1},\ldots,\mathbf{x}_r],
\]
where
\[
    T_0=\mathcal W[\mathbf{x}_1,\ldots,\mathbf{x}_r]
    \quad\text{and}\quad
    T_r=\mathcal W[\mathbf{y}_1,\ldots,\mathbf{y}_r].
\]
By multilinearity,
\begin{align}
&\mathcal W[\mathbf{x}_1,\ldots,\mathbf{x}_r]
-\mathcal W[\mathbf{y}_1,\ldots,\mathbf{y}_r] \nonumber 
\quad=
\sum_{k=1}^r(T_{k-1}-T_k) \\ 
&\quad=
\sum_{k=1}^r
\mathcal W[
    \mathbf{y}_1,\ldots,\mathbf{y}_{k-1},
    \mathbf{x}_k-\mathbf{y}_k,
    \mathbf{x}_{k+1},\ldots,\mathbf{x}_r
].
 \label{eq:telescoping-net}
\end{align}

We claim that every summand in \eqref{eq:telescoping-net} has absolute value at most $\varepsilon M$. 
This is immediate if $\mathbf{x}_k=\mathbf{y}_k$. 
Otherwise, define
\[
    \mathbf{u}_k
    :=
    \frac{\mathbf{x}_k-\mathbf{y}_k}{\|\mathbf{x}_k-\mathbf{y}_k\|_2}.
\]
Then $\|\mathbf{u}_k\|_2=1$, and multilinearity in the $k$-th argument gives
\[
\begin{aligned}
\left|
\mathcal W[
    \mathbf{y}_1,\ldots,\mathbf{y}_{k-1},
    \mathbf{x}_k-\mathbf{y}_k,
    \mathbf{x}_{k+1},\ldots,\mathbf{x}_r
]
\right| 
&=
\|\mathbf{x}_k-\mathbf{y}_k\|_2
\left|
\mathcal W[
    \mathbf{y}_1,\ldots,\mathbf{y}_{k-1},
    \mathbf{u}_k,
    \mathbf{x}_{k+1},\ldots,\mathbf{x}_r
]
\right| \\
&\quad\leq
M\|\mathbf{x}_k-\mathbf{y}_k\|_2
\leq
\varepsilon M.
\end{aligned}
\]
It now follows from \eqref{eq:telescoping-net} and the triangle inequality that
\[
\begin{aligned}
|\mathcal W[\mathbf{x}_1,\ldots,\mathbf{x}_r]|
&\leq
|\mathcal W[\mathbf{y}_1,\ldots,\mathbf{y}_r]|
+
\sum_{k=1}^r
\left|
\mathcal W[
    \mathbf{y}_1,\ldots,\mathbf{y}_{k-1},
    \mathbf{x}_k-\mathbf{y}_k,
    \mathbf{x}_{k+1},\ldots,\mathbf{x}_r
]
\right| \\
&\leq
M_{\mathcal N}+r\varepsilon M.
\end{aligned}
\]
Since $\mathbf{x}_1,\ldots,\mathbf{x}_r$ were arbitrary unit vectors, taking the supremum over all such $r$-tuples yields
\[
    M\leq M_{\mathcal N}+r\varepsilon M.
\]
Hence, whenever $r\varepsilon<1$,
\[
    M
    \leq
    \frac{1}{1-r\varepsilon}M_{\mathcal N}.
\]
For $\varepsilon=1/(2r)$, we have
\begin{align}
    M\leq 2M_{\mathcal N}.
 \label{eq:net-to-sphere}
\end{align}
Let $C:=2A$. 
By \eqref{eq:net-to-sphere},
\[
    \{M>C\sqrt n\}
    =
    \{M>2A\sqrt n\}
    \subseteq
    \{M_{\mathcal N}>A\sqrt n\}.
\]
Combining this inclusion with \eqref{eq:net-union-bound}, we obtain
\[
\begin{aligned}
    \mathbb P\{M>C\sqrt n\}
    \leq
    \mathbb P\{M_{\mathcal N}>A\sqrt n\} 
    \leq
    4e^{-cn}.
\end{aligned}
\]
Here $A=A(r)$, $C=2A$, and $c=c(r)>0$ depend only on the fixed integer $r$. 
This completes the proof.
\end{proof}

\begin{proof}[Proof of the upper bounds of (\ref{equ_1}) and (\ref{equ_2}) in Theorem \ref{thm:random-spectrum}]
Assume that $r\geq 2$. 
On the event in Lemma~\ref{lem:inj}, we have
\[
    \|\mathcal W\|_E\leq C\sqrt n.
\]
Let $\mathbf{x}\in\mathbb R^n$ satisfy $\|\mathbf{x}\|_r=1$. 
By the $r$-homogeneity of the map $\mathbf{x}\mapsto\mathcal W \mathbf{x}^r$, we have
\[
    |\mathcal W \mathbf{x}^r|
    \leq
    \|\mathcal W\|_E\|\mathbf{x}\|_2^r.
\]
Indeed, if $\mathbf{x}\neq 0$, then with $\mathbf{u}=\mathbf{x}/\|\mathbf{x}\|_2$,
\[
    \mathcal W \mathbf{x}^r
    =
    \|\mathbf{x}\|_2^r\mathcal W \mathbf{u}^r,
    \qquad \|\mathbf{u}\|_2=1.
\]
Since $r\geq2$, the standard comparison of $\ell_p$-norms gives
\[
    \|\mathbf{x}\|_2
    \leq
    n^{1/2-1/r}\|\mathbf{x}\|_r
    =
    n^{1/2-1/r}.
\]
Consequently,
\[
\begin{aligned}
    |\mathcal W \mathbf{x}^r|
    \leq
    C\sqrt n\,
    \left(n^{1/2-1/r}\right)^r 
    =
    C\sqrt n\,n^{r/2-1} 
    =
    Cn^{(r-1)/2}.
\end{aligned}
\]
Since the preceding estimate holds for all $\mathbf{x}\in\mathbb R^n$ satisfying $\|\mathbf{x}\|_r=1$, it follows that
\[
    R(\mathcal W)
    =
    \sup_{\|\mathbf{x}\|_r=1}|\mathcal W \mathbf{x}^r|
    \leq
    Cn^{(r-1)/2}.
\]
Likewise,
\[
    \lambda^+(\mathcal W)
    =
    \sup_{\|\mathbf{x}\|_r=1}\mathcal W \mathbf{x}^r
    \leq
    Cn^{(r-1)/2},
\]
and
\[
\begin{aligned}
    -\lambda^-(\mathcal W)
    =
    \sup_{\|\mathbf{x}\|_r=1}\bigl(-\mathcal W \mathbf{x}^r\bigr) 
    \leq
    \sup_{\|\mathbf{x}\|_r=1}|\mathcal W \mathbf{x}^r| 
    \leq
    Cn^{(r-1)/2}.
\end{aligned}
\]
This proves the claimed upper bounds for $R(\mathcal W)$, $\lambda^+(\mathcal W)$, and $-\lambda^-(\mathcal W)$.
\end{proof}

\subsection{Lower bounds for (\ref{equ_1}) and (\ref{equ_2})}

\begin{lemma}
\label{lem:two-sided-lower}
Assume that $r\geq 2$ and $p\in(0,1)$ are fixed. 
Then there exist constants $c=c(r,p)>0$, $c'=c'(r,p)>0$, and $C=C(r,p)>0$ such that, with probability at least $1-Ce^{-c'n}$, there exist real vectors $\mathbf{x}^+,\mathbf{x}^-\in\mathbb R^n$ satisfying
$
    \|\mathbf{x}^+\|_r=\|\mathbf{x}^-\|_r=1,
$
and
\[
    \mathcal W(\mathbf{x}^+)^r
    \geq c n^{(r-1)/2},
    \qquad
    \mathcal W(\mathbf{x}^-)^r
    \leq -c n^{(r-1)/2}.
\]
\end{lemma}

\begin{proof}
Set
$
    m:=\lfloor n/r\rfloor.
$
Choose pairwise disjoint subsets
\[
    V_1,\ldots,V_r\subseteq[n],
    \qquad |V_1|=\cdots=|V_r|=m.
\]
Define
$
    a:=(rm)^{-1/r}.
$
For each $i\in V_r$, let
\[
    S_i
    :=
    \sum_{\substack{v_1\in V_1,\ldots,v_{r-1}\in V_{r-1}}}
    \xi_{\{v_1,\ldots,v_{r-1},i\}}.
\]
The sum contains
$
    M:=m^{r-1}
$
terms.
For distinct $i,i'\in V_r$, the hyperedges appearing in $S_i$ and $S_{i'}$ are disjoint. 
Hence the random variables $(S_i)_{i\in V_r}$ are independent.
Moreover, all the $S_i$ have the same distribution. 
Let
\[
    \sigma^2:=\mathbb E\xi_e^2=p(1-p),
    \qquad
    \mu_4:=\mathbb E\xi_e^4.
\]
Since $\mathbb E\xi_e=0$, independence gives
\begin{align}
 \mathbb E S_i^2=M\sigma^2.
 \label{eq:second-moment-Si}
\end{align}

We next estimate the fourth moment. 
Write
\[
    S_i=\sum_{j=1}^M Y_j,
\]
where $Y_1,\ldots,Y_M$ are independent copies of $\xi_e$.
When expanding $(\sum_jY_j)^4$, all terms containing a first power of some $Y_j$ vanish after taking expectations, because $\mathbb EY_j=0$. 
The only remaining terms are those in which one index appears four times, or two distinct indices each appear twice. 
Consequently,
\begin{align}
 \mathbb E S_i^4=\sum_{j=1}^M\mathbb EY_j^4+6\sum_{1\leq j<k\leq M}\mathbb EY_j^2\,\mathbb EY_k^2=M\mu_4+3M(M-1)\sigma^4.
 \label{eq:fourth-expansion}
\end{align}
For the centered Bernoulli variable
\[
    \xi_e=
    \begin{cases}
        1-p,&\text{with probability }p,\\
        -p,&\text{with probability }1-p,
    \end{cases}
\]
we have
$
\begin{aligned}
    \mu_4
    =
    p(1-p)^4+(1-p)p^4
    =
    p(1-p)\bigl((1-p)^3+p^3\bigr).
\end{aligned}
$
Since $\sigma^2=p(1-p)$, it follows that
\begin{align}
    \mu_4
    =
    \frac{(1-p)^3+p^3}{p(1-p)}\,\sigma^4
    \leq C_p^{\prime}\sigma^4,
 \label{eq:mu4-bound}
\end{align}
where $C_p^{\prime}<\infty$ depends only on the fixed parameter $p$.
Combining \eqref{eq:fourth-expansion} and
\eqref{eq:mu4-bound}, and using $M\leq M^2$ and
$M(M-1)\leq M^2$, we obtain
\[
\begin{aligned}
    \mathbb E S_i^4
    \leq
    C_p^{\prime}M\sigma^4+3M(M-1)\sigma^4
    \leq
    (C_p^{\prime}+3)M^2\sigma^4.
\end{aligned}
\]
Let $C_p = C_p^{\prime}+3$.
Then
\begin{align}
    \mathbb E S_i^4
    \leq C_pM^2\sigma^4.
\label{eq:fourth-moment-Si}
\end{align}
By Lemma~\ref{lem:paley-zygmund} with \(\theta=1/2\) and \(X=S_i^2\), we obtain 
\[
\begin{aligned}
    \mathbb P\left\{
        |S_i|\geq\sqrt{\frac{M\sigma^2}{2}}
    \right\}
    =
    \mathbb P\left\{
        S_i^2\geq\frac12\mathbb ES_i^2
    \right\}
    \geq
    \frac{(\mathbb ES_i^2)^2}{4\mathbb ES_i^4}.
\end{aligned}
\]
Using \eqref{eq:second-moment-Si} and \eqref{eq:fourth-moment-Si}, this yields
\[
\begin{aligned}
    \mathbb P\left\{
        |S_i|\geq\sqrt{\frac{M\sigma^2}{2}}
    \right\}
    \geq
    \frac{M^2\sigma^4}
    {4C_pM^2\sigma^4}
    =
    \frac{1}{4C_p}.
\end{aligned}
\]
Define
\[
    q_p:=\frac{1}{4C_p}>0.
\]
Now define the indicator variables
\[
    I_i
    :=
    \mathbf 1_{\left\{
        |S_i|\geq\sqrt{M\sigma^2/2}
    \right\}},
    \qquad i\in V_r.
\]
Since the $S_i$ are independent, the variables $I_i$ are independent. 
Since the $S_i$ are identically distributed, the variables $I_i$ are also identically distributed. 
In particular, there exists a number
$
    p_0
    :=
    \mathbb P\left\{
        |S_i|\geq\sqrt{M\sigma^2/2}
    \right\}
$
such that
\[
    I_i\sim\operatorname{Bernoulli}(p_0),
    \qquad
    p_0\geq q_p.
\]
Consequently,
\[
    K:=\sum_{i\in V_r}I_i
    \sim\operatorname{Binomial}(m,p_0).
\]
By Lemma~\ref{lem:chernoff-binomial-lower} with \(\delta=1/2\), we obtain
\[
    \mathbb P\left\{
        K\leq\frac12mp_0
    \right\}
    \leq
    \exp\left(-\frac18mp_0\right)
    \leq
    \exp\left(-\frac18q_pm\right).
\]
Since $q_p\leq p_0$,
\[
    \left\{K<\frac12mq_p\right\}
    \subseteq
    \left\{K<\frac12mp_0\right\}.
\]
Therefore,
\[
    \mathbb P\left\{
        \sum_{i\in V_r}I_i<\frac12q_pm
    \right\}
    \leq e^{-c_pm}
\]
for some constant $c_p>0$.
On the event
\[
    \sum_{i\in V_r}I_i\geq\frac12q_pm,
\]
we have, for every $i\in V_r$,
\[
    |S_i|
    \geq
    \sqrt{\frac{M\sigma^2}{2}}\,I_i.
\]
Indeed, if $I_i=1$, this is exactly the definition of $I_i$, whereas if $I_i=0$, the right-hand side is zero. 
Thus
\[
\begin{aligned}
    \sum_{i\in V_r}|S_i|
    \geq
    \sqrt{\frac{M\sigma^2}{2}}
    \sum_{i\in V_r}I_i
    \geq
    \frac12q_pm\sqrt{\frac{M\sigma^2}{2}}.
\end{aligned}
\]
Since $M=m^{r-1}$,
\begin{align}
    \sum_{i\in V_r}|S_i|
    \geq
    \frac{q_p\sigma}{2\sqrt 2}
    m\sqrt{m^{r-1}}
    =
    c_pm^{(r+1)/2}
 \label{eq:sum-absolute-Si}
\end{align}
for some constant $c_p>0$. 
Hence, except with probability at most
$e^{-c_pm}$,
\[
    \sum_{i\in V_r}|S_i|
    \geq c_pm^{(r+1)/2}.
\]

We next construct the vectors producing the positive and negative values of the multilinear form. 
Define
\[
    \eta_i:=\operatorname{sgn}(S_i),
    \qquad i\in V_r,
\]
with the convention $\eta_i=1$ when $S_i=0$.
Define $\mathbf{x}^+,\mathbf{x}^-\in\mathbb R^n$ by
\[
    x_v^+
    :=
    \begin{cases}
        a,
        & v\in V_1\cup\cdots\cup V_{r-1},\\
        a\eta_v,
        & v\in V_r,\\
        0,
        & v\notin V_1\cup\cdots\cup V_r,
    \end{cases}
\]
and
\[
    x_v^-
    :=
    \begin{cases}
        a,
        & v\in V_1\cup\cdots\cup V_{r-1},\\
        -a\eta_v,
        & v\in V_r,\\
        0,
        & v\notin V_1\cup\cdots\cup V_r.
    \end{cases}
\]
Both vectors have exactly $rm$ nonzero coordinates, each of absolute value $a$. 
Therefore,
\[
    \|\mathbf{x}^\pm\|_r^r
    =
    rm\,a^r
    =
    rm\cdot\frac1{rm}
    =
    1,
\]
and hence
$
    \|\mathbf{x}^+\|_r=\|\mathbf{x}^-\|_r=1.
$
Let
$
    V:=V_1\cup\cdots\cup V_r
$
and define the family of cross-block hyperedges
\[
    \mathcal E_\times
    :=
    \left\{
        \{v_1,\ldots,v_r\}:
        v_j\in V_j,\ j=1,\ldots,r
    \right\}.
\]
Every edge in $\mathcal E_\times$ contains exactly one vertex from each block.
The contribution of $\mathcal E_\times$ to $\mathcal W(\mathbf{x}^+)^r$ is
\[
\begin{aligned}
    L
    &:=
    ra^r
    \sum_{\substack{v_1\in V_1,\ldots,v_r\in V_r}}
    \xi_{\{v_1,\ldots,v_r\}}\eta_{v_r}\\
    &=
    ra^r
    \sum_{i\in V_r}\eta_i
    \sum_{\substack{v_1\in V_1,\ldots,v_{r-1}\in V_{r-1}}}
    \xi_{\{v_1,\ldots,v_{r-1},i\}}\\
    &=
    ra^r
    \sum_{i\in V_r}\eta_iS_i\\
    &=
    ra^r
    \sum_{i\in V_r}|S_i|.
\end{aligned}
\]
For $\mathbf{x}^-$, the coordinates on $V_1,\ldots,V_{r-1}$ are unchanged, while the coordinate on $V_r$ is multiplied by $-1$.
Every edge in $\mathcal E_\times$ contains exactly one vertex from $V_r$. 
Hence its contribution changes sign, and the contribution of $\mathcal E_\times$ to $\mathcal W(\mathbf{x}^-)^r$ is $-L.$
On the event in \eqref{eq:sum-absolute-Si}, using $a^r=(rm)^{-1}$, we have
\begin{align}
    L
    =
    ra^r\sum_{i\in V_r}|S_i|
    \geq
    r(rm)^{-1}c_pm^{(r+1)/2}
    =
    c_{r,p}m^{(r-1)/2}
 \label{eq:main-lower}
\end{align}
for some constant $c_{r,p}>0$.

It remains to control the contributions from all other edges.
Define
\[
    \mathcal E_{\mathrm{rem}}
    :=
    \binom{V}{r}\setminus\mathcal E_\times.
\]
Edges containing a vertex outside $V$ make no contribution to $\mathcal W(\mathbf{x}^\pm)^r$, because $\mathbf{x}^\pm$ vanishes outside $V$.
Thus we write
\[
    \mathcal W(\mathbf{x}^+)^r=L+R_+,
    \qquad
    \mathcal W(\mathbf{x}^-)^r=-L+R_-,
\]
where
\[
    R_\pm
    =
    r\sum_{e\in\mathcal E_{\mathrm{rem}}}
    \xi_e\prod_{v\in e}x_v^\pm.
\]
The key point is that the coefficients in $R_\pm$ depend on the random signs $\eta_i$. 
We therefore condition on the values of the random variables $(S_i)_{i\in V_r}$. 
After this conditioning, the signs $\eta_i=\operatorname{sgn}(S_i)$ are fixed, and therefore the vectors $\mathbf{x}^\pm$ and all coefficients in $R_\pm$ are fixed.
On the other hand, the random variables $S_i$ depend only on the edge variables indexed by $\mathcal E_\times$, whereas $R_\pm$ involves only the edge variables indexed by $\mathcal E_{\mathrm{rem}}$. 
These two edge families are disjoint.
Since all edge variables $(\xi_e)_e$ are independent, conditional on $(S_i)_{i\in V_r}$ the variables
$
    (\xi_e)_{e\in\mathcal E_{\mathrm{rem}}}
$
remain independent and have the same centered distributions as before.
For either choice of sign, write
\[
    R_\pm
    =
    \sum_{e\in\mathcal E_{\mathrm{rem}}}
    c_e^\pm\xi_e,
    \qquad
    c_e^\pm:=r\prod_{v\in e}x_v^\pm.
\]
Since every nonzero coordinate of $\mathbf{x}^\pm$ has absolute value $a$,
\[
    |c_e^\pm|\leq ra^r.
\]
Moreover,
\[
    |\mathcal E_{\mathrm{rem}}|
    \leq
    \binom{rm}{r}
    \leq
    (rm)^r.
\]
Consequently,
\[
\begin{aligned}
    \sum_{e\in\mathcal E_{\mathrm{rem}}}(c_e^\pm)^2
    \leq
    (rm)^r(ra^r)^2
    =
    (rm)^r r^2(rm)^{-2}
    =
    r^2(rm)^{r-2}
    \leq
    C_rm^{r-2}.
\end{aligned}
\]
By Lemma~\ref{lem:Hoeffding} applied with \(X_k=Y_k\), \(a_k=\alpha_k\), and \(b_k=\beta_k\), if the \(Y_k\) are independent, centered, and satisfy \(Y_k\in[\alpha_k,\beta_k]\) almost surely, then
\[
    \mathbb P\left\{
        \left|\sum_{k=1}^m Y_k\right|\geq t
    \right\}
    \leq
    2\exp\left(
        -\frac{2t^2}
        {\sum_{k=1}^m(\beta_k-\alpha_k)^2}
    \right).
\]
Applying this to
\[
    Y_e=c_e^\pm\xi_e,
\]
we note that $\xi_e\in[-p,1-p]$, so the length of the interval
containing $Y_e$ is
\[
    |c_e^\pm|\bigl((1-p)-(-p)\bigr)=|c_e^\pm|.
\]
Therefore, conditional on the values of $(S_i)_{i\in V_r}$,
\begin{align}
 \mathbb P\left\{
    |R_\pm|\geq t
    \,\middle|\,
    (S_i)_{i\in V_r}
 \right\}
 \leq
 2\exp\left(
    -\frac{2t^2}
    {\sum_{e\in\mathcal E_{\mathrm{rem}}}(c_e^\pm)^2}
 \right)
 \leq
 2\exp\left(
    -\frac{2t^2}{C_rm^{r-2}}
 \right).
 \label{eq:conditional-hoeffding}
\end{align}
Choose
\[
    t:=\frac14c_{r,p}m^{(r-1)/2}.
\]
Then
\[
    \frac{t^2}{m^{r-2}}
    =
    \frac{c_{r,p}^2}{16}
    \frac{m^{r-1}}{m^{r-2}}
    =
    \frac{c_{r,p}^2}{16}m.
\]
Thus \eqref{eq:conditional-hoeffding} gives
\[
\mathbb P\left\{
    |R_\pm|\geq
    \frac14c_{r,p}m^{(r-1)/2}
    \,\middle|\,
    (S_i)_{i\in V_r}
\right\}
\leq
2e^{-c_{r,p}'m}
\]
for some $c_{r,p}'>0$. 
The bound is uniform in the values of $(S_i)_{i\in V_r}$. 
Averaging over these variables therefore gives the same unconditional estimate:
\begin{align}
\mathbb P\left\{
    |R_\pm|\geq
    \frac14c_{r,p}m^{(r-1)/2}
\right\}
\leq
2e^{-c_{r,p}'m}.
\label{eq:remainder-bound}
\end{align}
Applying the union bound to \eqref{eq:remainder-bound}, we obtain
\begin{align}
&\mathbb P\left\{
    |R_+|+|R_-|
    >
    \frac12c_{r,p}m^{(r-1)/2}
\right\} \nonumber \\ \nonumber
&\qquad\leq
\mathbb P\left\{
    |R_+|>
    \frac14c_{r,p}m^{(r-1)/2}
\right\}
+
\mathbb P\left\{
    |R_-|>
    \frac14c_{r,p}m^{(r-1)/2}
\right\}\\
&\qquad\leq
4e^{-c_{r,p}'m}.
\label{eq:remainder-sum-bound}
\end{align}
Combining \eqref{eq:main-lower} and
\eqref{eq:remainder-sum-bound}, we find that, except with
probability at most $Ce^{-c_{r,p}m}$,
\[
    L\geq c_{r,p}m^{(r-1)/2}
\]
and
\[
    |R_+|+|R_-|
    \leq
    \frac12c_{r,p}m^{(r-1)/2}.
\]
On this event,
\[
\begin{aligned}
    \mathcal W(\mathbf{x}^+)^r
    =L+R_+
    \geq L-|R_+|
    \geq
    c_{r,p}m^{(r-1)/2}
    -
    \frac12c_{r,p}m^{(r-1)/2}
    =
    \frac12c_{r,p}m^{(r-1)/2},
\end{aligned}
\]
and similarly,
\[
\begin{aligned}
    \mathcal W(\mathbf{x}^-)^r
    =-L+R_-
    \leq -L+|R_-|
    \leq
    -c_{r,p}m^{(r-1)/2}
    +
    \frac12c_{r,p}m^{(r-1)/2}
    =
    -\frac12c_{r,p}m^{(r-1)/2}.
\end{aligned}
\]

Finally, since $r$ is fixed and
$
    m=\lfloor n/r\rfloor,
$
we have, for $n\geq 2r$,
$
    m\geq\frac{n}{2r}.
$
Consequently,
\[
    m^{(r-1)/2}
    \geq
    (2r)^{-(r-1)/2}n^{(r-1)/2},
\]
and
\[
    e^{-c_{r,p}m}
    \leq
    e^{-c_{r,p}'n}
\]
after changing the constant in the exponent. 
Absorbing all constants depending only on $r$ and $p$ into $c$, $c'$, and $C$, we obtain
\[
    \mathcal W(\mathbf{x}^+)^r
    \geq c n^{(r-1)/2},
    \qquad
    \mathcal W(\mathbf{x}^-)^r
    \leq -c n^{(r-1)/2}
\]
with probability at least $1-Ce^{-c'n}$. This proves the lemma.
\end{proof}

\begin{proof}[Proof of the lower bounds of (\ref{equ_1}) and (\ref{equ_2}) in Theorem \ref{thm:random-spectrum}]
By Lemma~\ref{lem:two-sided-lower}, with probability at least $1-Ce^{-cn}$, there exist vectors $\mathbf{x}^+,\mathbf{x}^-\in\mathbb R^n$ such that
\[
    \|\mathbf{x}^+\|_r=\|\mathbf{x}^-\|_r=1,
\]
and
\[
    \mathcal W(\mathbf{x}^+)^r
    \geq c_1n^{(r-1)/2},
    \qquad
    \mathcal W(\mathbf{x}^-)^r
    \leq -c_1n^{(r-1)/2}.
\]
Therefore,
\[
    \lambda^+(\mathcal W)
    =
    \sup_{\|\mathbf{x}\|_r=1}\mathcal W \mathbf{x}^r
    \geq
    \mathcal W(\mathbf{x}^+)^r
    \geq c_1n^{(r-1)/2},
\]
and
\[
\begin{aligned}
    -\lambda^-(\mathcal W)
    =
    \sup_{\|\mathbf{x}\|_r=1}(-\mathcal W \mathbf{x}^r)
    \geq
    -\mathcal W(\mathbf{x}^-)^r
    \geq
    c_1n^{(r-1)/2}.
\end{aligned}
\]
Moreover,
\[
    \lambda^+(\mathcal W)
    \leq R(\mathcal W)
\]
and
\[
\begin{aligned}
    -\lambda^-(\mathcal W)
    =
    \sup_{\|\mathbf{x}\|_r=1}(-\mathcal W \mathbf{x}^r)
    \leq
    \sup_{\|\mathbf{x}\|_r=1}|\mathcal W \mathbf{x}^r|
    =
    R(\mathcal W).
\end{aligned}
\]
This proves the lower bounds of \eqref{equ_1} and \eqref{equ_2}.
\end{proof}

\subsection{The upper and lower bounds for spectral radius}

\begin{proof}[Proof of (\ref{equ_3}) in Theorem~\ref{thm:random-spectrum}]
We first prove the upper bound for the spectral radius.
Let $(\lambda,\mathbf{v})$ be a complex eigenpair of $\mathcal W$, so that
\begin{align}
    \mathcal W \mathbf{v}^{r-1}
    =
    \lambda \mathbf{v}^{[r-1]},
\label{eq:complex-eigen-equation}
\end{align}
where
$
    \mathbf{v}^{[r-1]}
    :=
    (v_1^{r-1},\ldots,v_n^{r-1}).
$
Normalize $\mathbf{v}$ so that
$
    \|\mathbf{v}\|_2=1.
$
By the duality formula for the Euclidean norm,
\[
    \|\mathbf{y}\|_2
    =
    \sup_{\|\mathbf{u}\|_2=1}
    |\langle \mathbf{u},\mathbf{y}\rangle|,
    \qquad \mathbf{y}\in\mathbb C^n,
\]
where
$
    \langle \mathbf{u},\mathbf{y}\rangle
    :=
    \sum_{i=1}^n\overline{u_i}y_i.
$
Applying this identity to
$
    \mathbf{y}=\mathcal W \mathbf{v}^{r-1},
$
we obtain
\[
\begin{aligned}
    \|\mathcal W \mathbf{v}^{r-1}\|_2
    =
    \sup_{\|\mathbf{u}\|_2=1}
    \left|
        \left\langle \mathbf{u},\mathcal W \mathbf{v}^{r-1}\right\rangle
    \right|
    =
    \sup_{\|\mathbf{u}\|_2=1}
    \left|
        \mathcal W[\mathbf{\overline u},\mathbf{v},\ldots,\mathbf{v}]
    \right|
    \leq
    \|\mathcal W\|_E.
\end{aligned}
\]
Indeed, $\|\mathbf{\overline u}\|_2=\|\mathbf{u}\|_2=1$ and $\|\mathbf{v}\|_2=1$.
On the event in Lemma~\ref{lem:inj}, we therefore have
\begin{align}
    \|\mathcal W \mathbf{v}^{r-1}\|_2
    \leq C\sqrt n.
\label{eq:contraction-upper}
\end{align}

Next, we estimate the norm of $\mathbf{v}^{[r-1]}$. 
We have
\[
\begin{aligned}
    \|\mathbf{v}^{[r-1]}\|_2
    =
    \left(\sum_{i=1}^n |v_i|^{2(r-1)}\right)^{1/2}
    =
    \|\mathbf{v}\|_{2(r-1)}^{r-1}.
\end{aligned}
\]
Since $2(r-1)\geq 2$, the comparison of $\ell_p$-norms gives
\[
    \|\mathbf{v}\|_{2(r-1)}
    \geq
    n^{\frac{1}{2(r-1)}-\frac12}\|\mathbf{v}\|_2.
\]
Using $\|\mathbf{v}\|_2=1$, we get
\[
    \|\mathbf{v}\|_{2(r-1)}
    \geq
    n^{-\frac{r-2}{2(r-1)}}.
\]
Consequently,
\begin{align}
    \|\mathbf{v}^{[r-1]}\|_2
    =
    \|\mathbf{v}\|_{2(r-1)}^{r-1}
    \geq
    n^{-(r-2)/2}.
\label{eq:coordinate-power-bound}
\end{align}
Taking Euclidean norms in the eigenvalue equation \eqref{eq:complex-eigen-equation}, we obtain
\[
    \|\mathcal W \mathbf{v}^{r-1}\|_2
    =
    |\lambda|\,\|\mathbf{v}^{[r-1]}\|_2.
\]
Combining \eqref{eq:contraction-upper} and \eqref{eq:coordinate-power-bound}, we conclude that
\[
\begin{aligned}
    |\lambda|
    =
    \frac{\|\mathcal W \mathbf{v}^{r-1}\|_2}
    {\|\mathbf{v}^{[r-1]}\|_2}
    \leq
    \frac{C\sqrt n}
    {n^{-(r-2)/2}}
    =
    Cn^{(r-1)/2}.
\end{aligned}
\]
This estimate holds for every complex eigenvalue $\lambda$ of $\mathcal W$. 
Hence
\[
    \rho(\mathcal W)
    =
    \max\{|\lambda|:\lambda\text{ is an eigenvalue of }
    \mathcal W\}
    \leq
    Cn^{(r-1)/2}.
\]

We now prove the lower bound. 
By Lemma~\ref{lem:two-sided-lower}, with probability at least $1-C_1e^{-c_1n}$, there exists a vector $\mathbf{x}^+\in\mathbb R^n$ such that
$
    \|\mathbf{x}^+\|_r=1
$
and
$
    \mathcal W(\mathbf{x}^+)^r
    \geq
    c_1n^{(r-1)/2}.
$
Therefore,
\[
\begin{aligned}
    \lambda^+(\mathcal W)
    =
    \sup_{\|\mathbf{x}\|_r=1}\mathcal W\mathbf{x}^r
    \geq
    \mathcal W(\mathbf{x}^+)^r
    \geq
    c_1n^{(r-1)/2}.
\end{aligned}
\]
By Lemma \ref{lem:rayleigh_H_eigen}, $\lambda^+(\mathcal W)$ is the largest H-eigenvalue of $\mathcal W$.
Since $\lambda^+(\mathcal W)\geq0$, it follows that
\[
\begin{aligned}
    \rho(\mathcal W)
    \geq
    |\lambda^+(\mathcal W)|
    =
    \lambda^+(\mathcal W)
    \geq
    c_1n^{(r-1)/2}.
\end{aligned}
\]

Finally, intersect the high-probability event from Lemma~\ref{lem:inj} with the high-probability event from Lemma~\ref{lem:two-sided-lower}. 
By the union bound, the intersection has probability at least $1-Ce^{-cn}$ for suitable constants $c,C>0$ depending only on $r$ and $p$. 
Thus,
\[
    c n^{(r-1)/2}
    \leq
    \rho(\mathcal W)
    \leq
    C n^{(r-1)/2}.
\]
This proves \eqref{equ_3}.
\end{proof}

\section{Extremal $H$-eigenvectors in a planted-clique model}

Theorem \ref{thm:random-spectrum} gives high-probability bounds for the extrema of the homogeneous polynomial associated with the centered adjacency tensor of a random hypergraph. 
We now study the corresponding extremal vectors in this section.

Fix $p\in(0,1)$ and a deterministic set $Q\subset[n]$ with $|Q|=k\ge r$. 
Consider the following random $r$-uniform hypergraph $H_Q$ on $[n]$: every $r$-subset contained in $Q$ is an edge, and every other $r$-subset is included independently with probability $p$. 
Write
\[
   H_e:=\mathbf 1_{\{e\in E(H_Q)\}},
   \qquad e\in\binom{[n]}{r}.
\]
Define tensors $\mathcal S_Q$ and $\mathcal W_Q$ by
\[
   (\mathcal S_Q)_{i_1\cdots i_r}
   :=
   \begin{cases}
       \frac{1-p}{(r-1)!},
       & \text{if $i_1,\ldots,i_r$ are pairwise distinct and }
         \{i_1,\ldots,i_r\}\subset Q,\\
       0, & \text{otherwise},
   \end{cases}
\]
and
\[
   (\mathcal W_Q)_{i_1\cdots i_r}
   :=
   \begin{cases}
       0,
       & \text{if $i_1,\ldots,i_r$ are pairwise distinct and }
         \{i_1,\ldots,i_r\}\subset Q,\\
       \frac{H_{\{i_1,\ldots,i_r\}}-p}{(r-1)!},
       & \text{if $i_1,\ldots,i_r$ are pairwise distinct and }
         \{i_1,\ldots,i_r\}\not\subset Q,\\
       0, & \text{otherwise}.
   \end{cases}
\]
Then the centered adjacency tensor of $H_Q$ is
$
   \mathcal T_Q=\mathcal S_Q+\mathcal W_Q.
$
Let
\[
   \mathbf u_Q:=k^{-1/r}\mathbf 1_Q,
\]
extended by zero outside $Q$. 
Then $\|\mathbf u_Q\|_r=1$. 
Thus
\[
   \mathcal S_Q\mathbf u_Q^r
   =
   (1-p)r\binom{k}{r}k^{-1}
   =
   \frac{1-p}{(r-1)!}(k-1)_{r-1}.
\]
Define
\[
   a_k:=\frac{1-p}{(r-1)!}(k-1)_{r-1}
   =\frac{1-p}{(r-1)!}(k-1)(k-2)\cdots(k-r+1).
\]
Thus
\begin{align}
   \mathcal S_Q\mathbf u_Q^r=a_k.
   \label{eq:planted-test-value}
\end{align}

\begin{lemma}
\label{lem:signal-stability}
Assume $r\ge 2$. For every $\mathbf x\in\mathbb R^n$ with $\|\mathbf x\|_r=1$,
\[
   |\mathcal S_Q\mathbf x^r|\le a_k.
   \label{eq:deterministic-extremal-upper}
\]
Moreover, there exists a constant $C_r>0$, depending only on $r$, such that
\[
   \bigl\||\mathbf x|-\mathbf u_Q\bigr\|_r^r
   \le
   C_r\left(1-\frac{|\mathcal S_Q\mathbf x^r|}{a_k}\right).
   \label{eq:deterministic-extremal-stability}
\]
Here $|\mathbf x|$ denotes the coordinatewise absolute value of $\mathbf x$.
\end{lemma}

\begin{proof}
By relabeling the coordinates, we may assume without loss of generality that $Q=[k]$. 
Let
\[
   \mathbf u^{(k)}:=k^{-1/r}\mathbf 1_k\in\mathbb R^k.
\]

We first consider a vector $\mathbf y\in\mathbb R^k$ satisfying $\|\mathbf y\|_r=1$. 
Let
\[
   \widetilde{\mathbf y}
   :=(y_1,\ldots,y_k,0,\ldots,0)\in\mathbb R^n
\]
be its zero extension to $\mathbb R^n$, and set $z_i:=k^{1/r}|y_i|$ for $i=1,\ldots,k$.
Then $z_i\ge0$ and
\[
   \sum_{i=1}^k z_i^r=k.
\]
Since
$
   a_k=\frac{1-p}{(r-1)!}(k-1)_{r-1},
$
we have
\[
\begin{aligned}
   \frac{\mathcal S_Q|\widetilde{\mathbf y}|^r}{a_k}
   =
    (1-p)r\sum_{\substack{I\subset[k]\\ |I|=r}}\prod_{i\in I}|y_i|
    \Big/
    \left((1-p)r\binom{k}{r}k^{-1}\right)
   =
   \frac1{\binom{k}{r}}
   \sum_{\substack{I\subset[k]\\|I|=r}}
   \prod_{i\in I}z_i
   =:G(\mathbf z).
\end{aligned}
\]
For each $r$-subset $I\subset[k]$, set
\[
   u_i:=z_i^{r/2},
   \qquad i\in I.
\]
By the arithmetic--geometric mean inequality,
\[
   \prod_{i\in I}z_i
   =
   \left(\prod_{i\in I}u_i\right)^{2/r}
   \le
   \left(\frac1r\sum_{i\in I}u_i\right)^2.
\]
Therefore,
\begin{align}
   \frac1r\sum_{i\in I}z_i^r-\prod_{i\in I}z_i
   &\ge
   \frac1r\sum_{i\in I}u_i^2
   -\left(\frac1r\sum_{i\in I}u_i\right)^2 \nonumber\\
   &=
   \frac1{r^2}
   \sum_{\substack{i<j\\i,j\in I}}(u_i-u_j)^2 \nonumber\\
   &=
   \frac1{r^2}
   \sum_{\substack{i<j\\i,j\in I}}
   \left(z_i^{r/2}-z_j^{r/2}\right)^2.
   \label{eq:clique-amgm-stability}
\end{align}
Averaging \eqref{eq:clique-amgm-stability} over all $r$-subsets of $[k]$, and using the fact that each pair $\{i,j\}$ belongs to exactly $\binom{k-2}{r-2}$ such subsets, yields
\begin{align}
   1-G(\mathbf z)
   \ge
   \frac{r-1}{r(k-1)}
   \sum_{i=1}^k
   \left(z_i^{r/2}-\overline{z^{r/2}}\right)^2,
   \label{eq:clique-variance-bound}
\end{align}
where
$
   \overline{z^{r/2}}
   :=\frac1k\sum_{i=1}^k z_i^{r/2}.
$
Set $q:=r/2$. 
Since $r\ge2$, we have $q\ge1$, and hence
\[
   |t-1|^q\le |t^q-1|,
   \qquad t\ge0.
\]
Moreover, by Cauchy--Schwarz and $k^{-1}\sum_{i=1}^k z_i^r=1$, then
$
   0\le\overline{z^{r/2}}\le1.
$
Consequently,
\begin{align}
   \frac1k\sum_{i=1}^k|z_i-1|^r
   &\le
   \frac1k\sum_{i=1}^k|z_i^{r/2}-1|^2 \nonumber\\
   &=
   2\left(1-\overline{z^{r/2}}\right) \nonumber\\
   &\le
   2\left(1-\left(\overline{z^{r/2}}\right)^2\right) \nonumber\\
   &=
   \frac2k\sum_{i=1}^k
   \left(z_i^{r/2}-\overline{z^{r/2}}\right)^2.
   \label{eq:clique-coordinate-distance}
\end{align}
Since
\[
   \bigl\||\mathbf y|-\mathbf u^{(k)}\bigr\|_r^r
   =
   \frac1k\sum_{i=1}^k|z_i-1|^r,
\]
combining \eqref{eq:clique-variance-bound} and \eqref{eq:clique-coordinate-distance} gives
\begin{align}
   \bigl\||\mathbf y|-\mathbf u^{(k)}\bigr\|_r^r
   \le
   \frac{2r}{r-1}\left(1-G(\mathbf z)\right).
   \label{eq:clique-stability}
\end{align}
In particular, $G(\mathbf z)\le1$. 
Thus, the maximum bound and the stability estimate hold for vectors supported on $Q$.

We now consider an arbitrary $\mathbf x\in\mathbb R^n$ satisfying
$\|\mathbf x\|_r=1$. Set
\[
   \delta:=\sum_{i\notin Q}|x_i|^r.
\]
If $\delta<1$, let
\[
   \mathbf x_Q:=(x_i)_{i\in Q}\in\mathbb R^k,
   \qquad
   \mathbf y:=\frac{\mathbf x_Q}{(1-\delta)^{1/r}}\in\mathbb R^k.
\]
Then $\|\mathbf y\|_r=1$. 
Let $\widetilde{\mathbf y}\in\mathbb R^n$ be the zero extension of $\mathbf y$ outside $Q$.
Define
\[
   t:=\frac{|\mathcal S_Q\mathbf x^r|}{a_k},
   \qquad
   \varepsilon:=1-t.
\]
Since $\mathcal S_Q$ is supported on $Q$, homogeneity and the triangle inequality give
\begin{align}
   t
   &\le
   \frac{\mathcal S_Q|\mathbf x|^r}{a_k}
   =
   (1-\delta)
   \frac{\mathcal S_Q|\widetilde{\mathbf y}|^r}{a_k}
   =(1-\delta)G(\mathbf z).
   \label{eq:planted-signal-ratio}
\end{align}
Since $G(\mathbf z)\le1$, this implies $0\le t\le1$.
Moreover, $t\le1-\delta$, and hence $\delta\le\varepsilon$.
Suppose first that $\delta\le1/2$. 
From \eqref{eq:planted-signal-ratio}, we obtain
\begin{align}
   1-G(\mathbf z)
   \le 1-\frac{t}{1-\delta} 
   =
   \frac{\varepsilon-\delta}{1-\delta}
   \le2\varepsilon.
   \label{eq:planted-clique-deficit}
\end{align}
Because
$
   |\mathbf x|_Q=(1-\delta)^{1/r}|\mathbf y|,
$
we have
\[
   \bigl\||\mathbf x|_Q-|\mathbf y|\bigr\|_r
   =
   1-(1-\delta)^{1/r}
   \le\delta^{1/r}.
\]
Also,
$
   \bigl\||\mathbf x|_{Q^c}\bigr\|_r^r=\delta.
$
Since $\widetilde{\mathbf y}$ is the zero extension of $\mathbf y$,
\[
\begin{aligned}
   \bigl\||\mathbf x|-|\widetilde{\mathbf y}|\bigr\|_r^r
   =
   \bigl\||\mathbf x|_Q-|\mathbf y|\bigr\|_r^r
   +\bigl\||\mathbf x|_{Q^c}\bigr\|_r^r
   =
   \left(1-(1-\delta)^{1/r}\right)^r+\delta
   \le2\delta
   \le2\varepsilon.
\end{aligned}
\]
Both $\widetilde{\mathbf y}$ and $\mathbf u_Q$ belong to $\mathbb R^n$. 
Therefore,
\[
   \bigl\||\mathbf x|-\mathbf u_Q\bigr\|_r
   \le
   \bigl\||\mathbf x|-|\widetilde{\mathbf y}|\bigr\|_r
   +
   \bigl\||\widetilde{\mathbf y}|-\mathbf u_Q\bigr\|_r.
\]
Since both $\widetilde{\mathbf y}$ and $\mathbf u_Q$ are supported on $Q$, their $n$-dimensional distance equals the corresponding $k$-dimensional distance:
\[
   \bigl\||\widetilde{\mathbf y}|-\mathbf u_Q\bigr\|_r^r
   =
   \bigl\||\mathbf y|-\mathbf u^{(k)}\bigr\|_r^r.
\]
Thus, by \eqref{eq:clique-stability} and \eqref{eq:planted-clique-deficit},
\[
\begin{aligned}
   \bigl\||\widetilde{\mathbf y}|-\mathbf u_Q\bigr\|_r^r
   \le
   \frac{2r}{r-1}\left(1-G(\mathbf z)\right)
   \le
   \frac{4r}{r-1}\varepsilon.
\end{aligned}
\]
Using $(a+b)^r\le2^{r-1}(a^r+b^r)$, we conclude that
\[
\begin{aligned}
   \bigl\||\mathbf x|-\mathbf u_Q\bigr\|_r^r
   \le
   2^{r-1}
   \left(
      \bigl\||\mathbf x|-|\widetilde{\mathbf y}|\bigr\|_r^r
      +
      \bigl\||\widetilde{\mathbf y}|-\mathbf u_Q\bigr\|_r^r
   \right)
   \le
   2^{r-1}
   \left(
      2+\frac{4r}{r-1}
   \right)\varepsilon.
\end{aligned}
\]

It remains to consider the case $\delta>1/2$. 
If $\delta<1$, then $\delta\le\varepsilon$, and therefore $\varepsilon>1/2$. 
On the other hand,
\[
   \bigl\||\mathbf x|-\mathbf u_Q\bigr\|_r
   \le
   \||\mathbf x|\|_r+\|\mathbf u_Q\|_r
   =2.
\]
Hence
\[
   \bigl\||\mathbf x|-\mathbf u_Q\bigr\|_r^r
   \le2^r
   \le2^{r+1}\varepsilon.
\]

Finally, if $\delta=1$, then $\mathbf x$ vanishes on $Q$, so $\mathcal S_Q\mathbf x^r=0$ and consequently $\varepsilon=1$. 
The same bound follows from
\[
   \bigl\||\mathbf x|-\mathbf u_Q\bigr\|_r^r\le2^r.
\]
Choosing $C_r$ larger than the constants appearing in the two cases completes the proof.
\end{proof}

We consider the range in which the deterministic value $a_k$ is large compared with the extremal scale of the random tensor. 
By Theorem \ref{thm:random-spectrum}, the random part $\mathcal W_Q$ satisfies
\begin{align}
   R(\mathcal W_Q)\le C n^{(r-1)/2}
   \label{eq:planted-random-upper}
\end{align}
with probability at least $1-Ce^{-cn}$. 

\begin{theorem}
\label{thm:large-planted}
There exist constants $C,c,\varepsilon_0>0$, depending only on $r$ and $p$, such that with probability at least $1-Ce^{-cn}$ the following holds.

Let $\eta\ge0$ and let $\mathbf x\in\mathbb R^n$ satisfy $\|\mathbf x\|_r=1$ and
\begin{align}
   |\mathcal T_Q\mathbf x^r|
   \ge R(\mathcal T_Q)-\eta.
   \label{eq:large-planted-near-extremizer}
\end{align}
If
\begin{align}
   \frac{n^{(r-1)/2}+\eta}{k^{r-1}}\le\varepsilon_0,
   \label{eq:large-planted-condition}
\end{align}
then
\begin{align}
   \bigl\||\mathbf x|-\mathbf u_Q\bigr\|_r^r
   \le
   C\frac{n^{(r-1)/2}+\eta}{k^{r-1}}.
   \label{eq:large-planted-stability}
\end{align}
In particular, if $k/\sqrt n\to\infty$ and $\eta=o(k^{r-1})$, then
\begin{align}
   \bigl\||\mathbf x|-\mathbf u_Q\bigr\|_r\longrightarrow0.
   \label{eq:large-planted-asymptotic}
\end{align}
\end{theorem}

\begin{proof}
Work on the event where \eqref{eq:planted-random-upper} holds.  
By \eqref{eq:planted-test-value} and the fact that $\mathcal W_Q$ vanishes on edges contained in $Q$,
\[
   \mathcal T_Q\mathbf u_Q^r=a_k.
\]
Therefore,
\begin{align}
   R(\mathcal T_Q)\ge a_k.
   \label{eq:large-planted-extremal-lower}
\end{align}
The near-extremizer condition \eqref{eq:large-planted-near-extremizer} and \eqref{eq:large-planted-extremal-lower} imply
$
   |\mathcal T_Q\mathbf x^r|\ge a_k-\eta.
$
Using $\mathcal T_Q=\mathcal S_Q+\mathcal W_Q$ and \eqref{eq:planted-random-upper}, we obtain
\[
\begin{aligned}
   |\mathcal S_Q\mathbf x^r|
   \ge
   |\mathcal T_Q\mathbf x^r|-|\mathcal W_Q\mathbf x^r|
   \ge a_k-\eta-Cn^{(r-1)/2}.
\end{aligned}
\]
Since $a_k=\frac{1-p}{(r-1)!}(k-1)_{r-1}$, for fixed $r,p$ and all $k\ge r$ there are positive constants, depending only on $r,p$, such that
$
   c_{r,p}k^{r-1}\le a_k\le C_{r,p}k^{r-1}.
$
Consequently,
\begin{align}
   1-\frac{|\mathcal S_Q\mathbf x^r|}{a_k}
   \le
   C_{r,p}\frac{n^{(r-1)/2}+\eta}{k^{r-1}}.
   \label{eq:large-planted-deficit}
\end{align}
Apply Lemma \ref{lem:signal-stability} to \eqref{eq:large-planted-deficit}. 
The condition \eqref{eq:large-planted-condition}, with $\varepsilon_0$ chosen sufficiently small, ensures that the right-hand side is in the range needed for the stability estimate. 
This proves \eqref{eq:large-planted-stability}.

Finally,
\[
   \frac{n^{(r-1)/2}}{k^{r-1}}
   =
   \left(\frac{\sqrt n}{k}\right)^{r-1}
   \longrightarrow0
\]
when $k/\sqrt n\to\infty$. 
Together with $\eta=o(k^{r-1})$, this gives \eqref{eq:large-planted-asymptotic}.
\end{proof}

The preceding theorem gives a distance estimate for every near-extremizer.
The following deterministic consequence converts that estimate into a statement
about recovering $Q$ from the largest coordinates of the vector.
For a vector $\mathbf x\in\mathbb R^n$, let $\widehat Q=\widehat Q(\mathbf x)$
be the set of the $k$ largest coordinates of $|\mathbf x|$, with ties broken
arbitrarily.

\begin{corollary}
\label{cor:support-recovery}
Under the hypotheses of Theorem~\ref{thm:large-planted}, let
$\widehat Q$ be the set of the $k$ largest coordinates of $|\mathbf x|$,
with ties broken arbitrarily. Then
\begin{align}
   \frac{|\widehat Q\triangle Q|}{k}
   \le
   2^r\bigl\||\mathbf x|-\mathbf u_Q\bigr\|_r^r.
   \label{eq:support-recovery}
\end{align}
\end{corollary}

\begin{proof}
Let
\[
   d:=|Q\setminus\widehat Q|
     =|\widehat Q\setminus Q|.
\]
Pair each omitted vertex $i\in Q\setminus\widehat Q$ with an included
vertex $j\in\widehat Q\setminus Q$. By the definition of $\widehat Q$,
$|x_j|\ge|x_i|$.
Put $s:=|x_i|$ and $t:=k^{-1/r}$.
Then
\[
   |s-t|^r+|x_j|^r
   \ge |s-t|^r+s^r
   \ge 2^{1-r}t^r
   =\frac{2^{1-r}}{k}.
\]
The second inequality follows by minimizing $|s-t|^r+s^r$ over $s\ge0$.
Summing over all $d$ pairs gives
\[
   \bigl\||\mathbf x|-\mathbf u_Q\bigr\|_r^r
   \ge 2^{1-r}\frac{d}{k}.
\]
Since $|\widehat Q\triangle Q|=2d$, this proves \eqref{eq:support-recovery}.
\end{proof}

Combining Corollary~\ref{cor:support-recovery} with
Theorem~\ref{thm:large-planted}, we obtain the following recovery guarantee.

\begin{corollary}
\label{cor:support-recovery-rate}
Under the hypotheses of Theorem~\ref{thm:large-planted}, with
$\widehat Q$ as in Corollary~\ref{cor:support-recovery}, there is a constant
$C'=C'(r,p)>0$ such that
\begin{align}
   \frac{|\widehat Q\triangle Q|}{k}
   \le
   C'\frac{n^{(r-1)/2}+\eta}{k^{r-1}}.
   \label{eq:support-recovery-rate}
\end{align}
In particular, if $k/\sqrt n\to\infty$ and $\eta=o(k^{r-1})$, then
\begin{align}
   \frac{|\widehat Q\triangle Q|}{k}\longrightarrow0.
   \label{eq:support-recovery-asymptotic}
\end{align}
\end{corollary}

\begin{proof}
By Corollary~\ref{cor:support-recovery},
\[
   \frac{|\widehat Q\triangle Q|}{k}
   \le
   2^r\bigl\||\mathbf x|-\mathbf u_Q\bigr\|_r^r.
\]
By Theorem~\ref{thm:large-planted},
\[
   \bigl\||\mathbf x|-\mathbf u_Q\bigr\|_r^r
   \le
   C\frac{n^{(r-1)/2}+\eta}{k^{r-1}}.
\]
Combining the two inequalities and taking $C'=2^rC$ proves
\eqref{eq:support-recovery-rate}.
Finally,
\[
   \frac{n^{(r-1)/2}}{k^{r-1}}
   =
   \left(\frac{\sqrt n}{k}\right)^{r-1}
   \longrightarrow0
\]
when $k/\sqrt n\to\infty$, and $\eta=o(k^{r-1})$ gives
$\eta/k^{r-1}\to0$. Hence the right-hand side of
\eqref{eq:support-recovery-rate} tends to $0$, proving
\eqref{eq:support-recovery-asymptotic}.
\end{proof}

\section*{Acknowledgement}

This work is supported by the National Natural Science Foundation of China (Grant No. 12671402) and the Fundamental Research Funds for the Central Universities (Grant No. 2412025QD038).

\end{CJK*}
\end{spacing}
\end{document}